\documentclass[11pt,a4paper]{amsart}
\usepackage[T1]{fontenc}
\usepackage{lmodern,amsmath,amssymb,amsthm,mathtools,xcolor}
\usepackage[marginparwidth=0pt,hmargin=24truemm,vmargin=22truemm]{geometry}
\definecolor{mylinkcolor}{RGB}{16,156,81}
\definecolor{mycitecolor}{RGB}{20,80,140}
\usepackage[colorlinks=true,linkcolor=mylinkcolor,citecolor=mycitecolor,urlcolor=mycitecolor]{hyperref}
\usepackage[nameinlink]{cleveref}
\hypersetup{bookmarksnumbered=true,bookmarksopen=true,pdftitle={There are infinitely many non-Wolstenholme and non-Wieferich primes},pdfauthor={Henrik Bachmann}}
\numberwithin{equation}{section}
\newtheorem*{mainthm}{Main Theorem}
\newtheorem{lem}{Lemma}
\theoremstyle{definition}
\newtheorem*{example}{Example}
\crefname{lem}{Lemma}{Lemmas}
\crefname{table}{Table}{Tables}
\crefformat{equation}{#2(#1)#3}
\newcommand{\Q}{\mathbb{Q}}
\DeclareMathOperator{\lcm}{lcm}
\title[Non-Wolstenholme and non-Wieferich primes]{There are infinitely many\\ non-Wolstenholme and non-Wieferich primes}
\author{Henrik Bachmann}
\address{Graduate School of Mathematics, Nagoya University, Nagoya, Japan}
\email{henrik.bachmann@math.nagoya-u.ac.jp}
\date{\today}
\begin{document}
\begin{abstract}
We prove that infinitely many primes $p$ do not divide the numerator of $B_{p-3}$ and that infinitely many odd primes $p$ satisfy $2^{p-1}\not\equiv1\pmod{p^2}$. Both proofs use a determinant method introduced by Matsusaka.
\end{abstract}
\maketitle

\section{Introduction}
Fermat's little theorem says that every odd prime $p$ divides $2^{p-1}-1$. If $p^2$ also divides $2^{p-1}-1$, then $p$ is called a \emph{Wieferich prime}. For example,
\[
 2^{1092}-1\equiv487\cdot1093^2\pmod{1093^3},\qquad 2^{3510}-1\equiv51\cdot3511^2\pmod{3511^3}\,,
\]
so $1093^2\mid 2^{1092}-1$ and $3511^2\mid 2^{3510}-1$. Thus $1093$ and $3511$ are Wieferich primes, and they are the only ones below $10^{18}$ (see \cite{P}).

For every prime $p\ge5$, Wolstenholme's congruence \cite{W} gives
\[
 \binom{2p}{p}\equiv2\pmod{p^3}\,.
\]
A prime $p\geq 5$ is called a \emph{Wolstenholme prime} if this congruence also holds modulo $p^4$. The only Wolstenholme primes up to $10^{11}$ are $16\,843$ and $2\,124\,679$ (see \cite[Theorem~1.1]{BHMT}).

The examples show that Wolstenholme and Wieferich primes seem to be very rare, but it is expected that there are infinitely many of each kind. What clearly should be the case is that there are infinitely many non-Wolstenholme primes and infinitely many non-Wieferich primes. Surprisingly, this obvious expectation does not seem to have been proved before. We give an elementary proof of this fact in this note using the method that Matsusaka developed in \cite{M}.

\begin{mainthm}\phantomsection\label{thm:main}
Each of the following sets of primes is infinite.
\[
 \left\{p\ge5:\binom{2p}{p}\not\equiv2\pmod{p^4}\right\},\qquad
 \left\{p>2:2^{p-1}\not\equiv1\pmod{p^2}\right\}.
\]
\end{mainthm}
A prime $p\ge5$ is a Wolstenholme prime if and only if it divides the numerator of the Bernoulli number $B_{p-3}$ (see \cite{BHMT}). For odd $k\ge3$, Kaneko and Zagier \cite{KZ} consider the elements
\[
 Z_{\mathcal A}(k)=\left(\frac{B_{p-k}}{k}\bmod p\right)_{p>k}\in\mathcal A=\prod_{p\text{ prime}}\mathbb F_p\Big/\bigoplus_{p\text{ prime}}\mathbb F_p\,,
\]
where two sequences give the same element of $\mathcal A$ if they agree for all but finitely many primes. These $Z_{\mathcal A}(k)$ lie in the space of finite multiple zeta values. By a conjecture of Kaneko and Zagier, finite multiple zeta values correspond to classical multiple zeta values modulo $\zeta(2)$. Under this conjectured isomorphism, $Z_{\mathcal A}(k)$ corresponds to the Riemann zeta value $\zeta(k)$. For odd $k\ge3$, the class of $\zeta(k)$ modulo $\zeta(2)$ is expected to be nonzero, so one expects $Z_{\mathcal A}(k)$ to be nonzero as well. The first statement of our theorem gives $Z_{\mathcal A}(3)\ne0$. Matsusaka proved in \cite[Theorem~1.1]{M} that at least one of $Z_{\mathcal A}(3)$ and $Z_{\mathcal A}(5)$ is nonzero. His determinant construction gives the main idea for our proof.

The second statement gives $\log_{\mathcal A}(2)=\bigl(\frac{2^{p-1}-1}{p}\bmod p\bigr)_{p>2}\ne0$, since the component at each non-Wieferich prime is nonzero. Matsusaka and Seki proved in \cite[Theorem~8.1]{MS} that zero is the only possible rational value of $\log_{\mathcal A}(2)$, and therefore we have $\log_{\mathcal A}(2)\notin\Q$. In \cite[Proposition~2(ii)]{Se} Seki showed that if there are infinitely many non-Wieferich primes, then there are nonzero finite multiple zeta values. For the second statement, only a conditional proof was known before as Silverman \cite{Si} showed that, assuming the abc conjecture, there are infinitely many non-Wieferich primes. 

\smallskip
{\bf Idea of the proof.} Suppose that all sufficiently large primes are Wolstenholme. Then the sum of inverse cubes in \cref{lem:sums} vanishes modulo each of them. Under the analogous assumption for Wieferich primes, the alternating harmonic sum vanishes instead. For each $m$ we construct a rational $2m\times2m$ matrix $K_m$ for the chosen sum and clear its denominators to obtain an integer matrix $A_m$. We take $m$ arbitrarily large with $q=24m+1$ prime. By \cref{lem:nonzero}, $K_m$ is invertible modulo $q$, so $\det A_m\ne0$.

Using the vanishing sum, \cref{lem:matrix} writes $K_m$ modulo each prime $6m<p<24m$ as a sum of at most $\frac{p}{12}+1$ matrices of rank at most one. If $K_m$ has rank $j$ modulo $p$, then $p^{2m-j}\mid\det A_m$. Since $K_m$ is fixed as $p$ varies, all these prime powers divide the same nonzero integer. Their product gives $\log|\det A_m|\ge\bigl(\frac{27}{2}+o(1)\bigr)m^2$, contradicting the upper bound $(13+o(1))m^2$ in \cref{lem:upper}, where we apply the prime number theorem to the least common multiples used to clear the denominators.

\section*{Acknowledgments}
The author thanks Toshiki Matsusaka for sharing an early version of \cite{M}, which was the main ingredient for this proof, and Shin-ichiro Seki for general discussions on the topic and for various helpful comments and suggestions. This project was partially supported by JSPS KAKENHI Grant Number JP26K22254.

\section{The interval sums and the rational matrices $K_m$}\label{sec:matrix}
In this section, we introduce the matrices $K_m$ and give the following (well-known) classification of Wolstenholme and Wieferich primes. 

\begin{lem}\label{lem:sums}
A prime $p>5$ is a
\renewcommand{\theenumi}{\thelem(\roman{enumi})}
\renewcommand{\labelenumi}{\textup{(\roman{enumi})}}
\begin{enumerate}
\item\label[lem]{lem:cube} Wolstenholme prime if and only if
\[
 \sum_{p/4<n<p/3}\frac1{n^3}\equiv0\pmod p\,,
\]
\item\label[lem]{lem:wieferich} Wieferich prime if and only if
\[
 \sum_{p/3<n<p/2}\frac{(-1)^{n-1}}n\equiv0\pmod p\,.
\]
\end{enumerate}
\end{lem}
\begin{proof}
For (i), the second congruence in \cite[proof of Proposition~3]{Se} with $2n=p-3$ gives $5B_{p-3}$ modulo $p$ for the sum of the inverse cubes. Since $p>5$, the claim follows from the characterization of Wolstenholme primes in the introduction.

For (ii), we subtract the case $N=2$ from the case $N=3$ in \cite[Theorem~3]{Se} and obtain
\[
 \sum_{p/3<n<p/2}\frac1n-\sum_{p/6<n<p/4}\frac1n\equiv-\frac{2^{p-1}-1}{p}\pmod p\,.
\]
The second sum is twice the sum of $\frac{1}{n}$ over the even integers in $\bigl(\frac{p}{3},\frac{p}{2}\bigr)$, so the left-hand side is the alternating sum in (ii).
\end{proof}

For each positive integer $m$ we define two rational $2m\times2m$ matrices, one for Wolstenholme primes and one for Wieferich primes. We write $K_m$ for the matrix in both cases. The row index $(a,r)$ and the column index $(b,s)$ range independently over the same $2m$ pairs. \Cref{tab:parameters} gives their ranges and the values of $\delta$ and $(\alpha,\beta)$ in each case.

\begin{table}[htbp]
\centering
\(\begin{array}{lcccc}
 &a,b&r,s&\delta&(\alpha,\beta)\\[2pt] \hline
 \text{Wolstenholme}&1,\ldots,m&1,2&1&\bigl(\frac{1}{4},\frac{1}{3}\bigr)\\[2pt]
 \text{Wieferich}&1,\ldots,2m&1&2&\bigl(\frac{1}{3},\frac{1}{2}\bigr)
\end{array}\)\par
\addvspace{\abovecaptionskip}
\setlength{\belowcaptionskip}{0pt}
\caption{Parameters for matrices $K_m$ in the the Wolstenholme and Wieferich case.}\label{tab:parameters}
\end{table}

In $K_m$ the row $(a,r)$ corresponds to the even rational function $E_{a,r}$ and the column $(b,s)$ to the odd rational function $O_{b,s}$, where
\[
 E_{a,r}(t)=\frac1{(t+a)^r}+\frac{(-1)^r}{(t-a)^r},\qquad
 O_{b,s}(t)=\frac1{(t+b)^s}-\frac{(-1)^s}{(t-b)^s}.
\]
To define the entry in row $(a,r)$ and column $(b,s)$, we expand $E_{a,r}(t)O_{b,s}(t)$ in partial fractions. Since this product is odd, there exist unique $d_k, c_k \in \Q$ such that
\begin{equation}\label{eq:pf}
 E_{a,r}(t)O_{b,s}(t)=\sum_{k=1}^{r+s}c_kO_{a,k}(t)+\sum_{k=1}^{r+s}d_kO_{b,k}(t)\,.
\end{equation}
When $a=b$ we set $d_k=0$ for all $k$. For $u\in\{a,b\}$ and $x\in\{\alpha,\beta\}$ we set
\[
 F_{u,k}^{(\delta)}(x)=\sum_{\substack{i\in\mathbb Z,\ i\equiv u\pmod\delta\\|i-x|<u}}\frac1{|i-x|^k}\,.
\]
For $m\geq 1$ we then define (for each of the two cases Wolstenholme/Wieferich) the rational $2m \times 2m$ matrices $K_m$ by replacing each $O_{u,k}(t)$ in \cref{eq:pf} by the difference of the sums in $\beta$ and $\alpha$, i.e.,
\begin{equation}\label{eq:K}
 (K_m)_{(a,r),(b,s)}=\sum_{k=1}^{r+s}c_k\bigl(F_{a,k}^{(\delta)}(\beta)-F_{a,k}^{(\delta)}(\alpha)\bigr)
 +\sum_{k=1}^{r+s}d_k\bigl(F_{b,k}^{(\delta)}(\beta)-F_{b,k}^{(\delta)}(\alpha)\bigr).
\end{equation}

\begin{example}
For $m=1$ we get the two matrices 
\[
 \begin{array}{@{}r@{}c@{\qquad}r@{}c@{}}
 K_1={}&\begin{pmatrix}-\dfrac{235}{36}&-\dfrac{1060}{27}\\ \noalign{\vskip 3pt} -\dfrac{3535}{108}&-\dfrac{224335}{1296}\end{pmatrix},&
 K_1={}&\begin{pmatrix}\dfrac{7}{4}&\dfrac{43}{45}\\ \noalign{\vskip 3pt} \dfrac{86}{45}&-\dfrac{1106}{225}\end{pmatrix}.\\ \noalign{\vskip 10pt}
 &\text{Wolstenholme}&&\text{Wieferich}
 \end{array}
\]

We calculate the entry in the first row and the second column the Wieferich case. Here the partial fractions are
\[
 E_{1,1}(t)O_{2,1}(t)=\frac{-2}{t^2-1}\cdot\frac{2t}{t^2-4}
 =\frac23\left(\frac1{t+1}+\frac1{t-1}-\frac1{t+2}-\frac1{t-2}\right)
 =\frac23\bigl(O_{1,1}(t)-O_{2,1}(t)\bigr).
\]
For $x=\frac{1}{3},\frac{1}{2}$ the only index in $F_{1,1}^{(2)}(x)$ is $i=1$, while the indices in $F_{2,1}^{(2)}(x)$ are $i=0,2$. Taking the differences of the values at $\frac{1}{2}$ and $\frac{1}{3}$ in \cref{eq:K} gives
\[
 (K_1)_{(1,1),(2,1)}=\frac23\left(\left(2-\frac32\right)-\left(\frac83-\frac{18}{5}\right)\right)=\frac{43}{45}\,.
\]
\end{example}

For Wolstenholme primes we sum over the integers in $\bigl(\frac{p}{4},\frac{p}{3}\bigr)$, and for Wieferich primes over the even integers in $\bigl(\frac{p}{3},\frac{p}{2}\bigr)$. In either case we denote this set by $$S_p=\delta\mathbb Z\cap(\alpha p,\beta p),$$where $\delta$ and $(\alpha,\beta)$ depend on the case (Wolstenholme or Wieferich) and are given in \cref{tab:parameters}.

\begin{lem}\label{lem:matrix}
For every Wolstenholme (resp. Wieferich) prime $p>6m$ we have
\[
 (K_m)_{(a,r),(b,s)}\equiv\sum_{t\in S_p}E_{a,r}(t)O_{b,s}(t)\pmod p\,.
\]
\end{lem}
\begin{proof}
We sum \cref{eq:pf} over $t\in S_p$. For each $O_{u,k}$ in the expansion we have
\[
 \sum_{t\in S_p}O_{u,k}(t)=\sum_{t\in S_p}\frac{1}{(t+u)^k}-(-1)^k\sum_{t\in S_p}\frac{1}{(t-u)^k}\,.
\]
In the first sum on the right we set $j=t+u$, and in the second we set $j=t-u$. Since $\delta=1$ or $2$ (depending on the case) both indices satisfy $j\equiv u\pmod\delta$.  We compare both sums with the sum over $\alpha p<j<\beta p$. At the upper limit $X=\beta p$ the first shift adds the terms with $X<j<X+u$, and the second shift removes the terms with $X-u<j<X$. Since the coefficient of $(t-u)^{-k}$ is $-(-1)^k$, the sum changes there by
\[
 \sum_{\substack{X<j<X+u\\j\equiv u\pmod\delta}}\frac1{j^k}
 +(-1)^k\sum_{\substack{X-u<j<X\\j\equiv u\pmod\delta}}\frac1{j^k}\,.
\]
The lower limit $X=\alpha p$ gives the same expression with the opposite sign, since there the first shift removes the terms with $X<j<X+u$ and the second shift adds the terms with $X-u<j<X$. Both limits are of the form $X=\frac{p}{d}$, and since $d\delta$ is $3$, $4$ or $6$, we can write $p=dQ+\varepsilon$ with $\delta\mid Q$ and $\varepsilon=\pm1$. Putting $j=Q+\varepsilon i$ we get $j-X=\varepsilon(i-\frac{1}{d})$ and $j\equiv\varepsilon(i-\frac{1}{d})\pmod p$. So $j\equiv\bigl|i-\frac{1}{d}\bigr|$ for $j>X$ and $-j\equiv\bigl|i-\frac{1}{d}\bigr|$ for $j<X$, and in the second case the sign is absorbed by the factor $(-1)^k$. In both cases $i\equiv u\pmod\delta$, so the above expression is congruent to $F_{u,k}^{(\delta)}(\frac{1}{d})$ modulo $p$. All denominators here are prime to $p$, since $0<|di-1|<du\le6m$ and $0<t-u<t+u<p$ for $t\in S_p$. The same holds for the coefficients $c_k$ and $d_k$, since nonzero differences of the poles have absolute value at most $a+b<p$.

In the original interval, the coefficient of $j^{-k}$ in the two sums for $O_{u,k}$ is $1-(-1)^k$, which vanishes even for $k$. Comparing the coefficients of $\frac{1}{t}$ at infinity in \cref{eq:pf} we get $c_1+d_1=0$. For Wolstenholme primes, all shifts run over the integers, so the simple poles cancel and the sum for $k=3$ is zero modulo $p$ by \cref{lem:cube}. In the Wieferich case the only odd order is $k=1$, and we sum over odd $j$ for odd $u$ and over even $j$ for even $u$. If $a$ and $b$ have the same parity, the two contributions cancel because $c_1+d_1=0$. If they have opposite parity, the contributions give a multiple of the odd sum minus the even sum, which vanishes by \cref{lem:wieferich}. This leaves \cref{eq:K} in both cases.
\end{proof}

\begin{lem}\label{lem:nonzero}
For a Wolstenholme (resp. Wieferich) prime $q=24m+1$ we have $$\det K_m\not\equiv0\pmod q\,.$$
\end{lem}
\begin{proof}
The elements of $S_q$ are $6m+1,\ldots,8m$ in the Wolstenholme case and $8m+2,8m+4,\ldots,12m$ in the Wieferich case. In both cases there are exactly $2m$ of them, and by \cref{lem:matrix} we have
\[
 K_m\equiv\bigl(E_{a,r}(t)\bigr)_{(a,r),\,t\in S_q}
 \bigl(O_{b,s}(t)\bigr)_{(b,s),\,t\in S_q}^{\,T}\pmod q\,.
\]
A relation among the rows of the first matrix gives an even rational function vanishing on $S_q$, hence also on $-S_q$. This gives $4m$ distinct zeros modulo $q$. Multiplying by the common denominator $\prod_{a=1}^{m}(t^2-a^2)^2$ or $\prod_{a=1}^{2m}(t^2-a^2)$ gives a polynomial of degree less than $4m$, which therefore needs to be zero. From the coefficients of $(t+a)^{-r}$ at each pole $-a$ we see that all coefficients of the linear combination vanish. The same argument works for the odd functions.
\end{proof}

\section{The integer matrix $A_m$}\label{sec:integer}
We write $L(N)=\lcm(1,\ldots,N)$ and set
\[
 M_a=
 \begin{cases}
  \max(m+a,4a)&\text{for Wolstenholme primes},\\
  \max(2m+a,3a)&\text{for Wieferich primes and even }a,\\
  2m+a&\text{for Wieferich primes and odd }a.
 \end{cases}
\]
To obtain $A_m$ from $K_m$, we multiply the row $(a,r)$ by $L(M_a)^r$ and the column $(b,s)$ by $L(M_b)^s$ in the Wolstenholme case. In the Wieferich case we use $2L(M_a)$ and $2L(M_b)$ instead.

\begin{lem}\label{lem:upper}
The entries of $A_m$ are integers and
\[
 |\det A_m|\le\exp\bigl((13+o(1))m^2\bigr).
\]
\end{lem}
\begin{proof}
When we expand $E_{a,r}O_{b,s}$, each term has one pole from $\{\pm a\}$ and one from $\{\pm b\}$. If the two poles are distinct, their difference has absolute value at most $a+b\le\min(M_a,M_b)$, so it divides both $L(M_a)$ and $L(M_b)$. The other denominators in \cref{eq:K} come from the powers of $\frac{d}{|di-1|}$ with $0<|di-1|<du$. Here we have $du\le M_u$, except possibly when $d=3$ and $u$ is odd in the Wieferich case. Then $i$ is also odd, so $\frac{|3i-1|}{2}$ is a positive integer smaller than $\frac{3u}{2}\le2m+u$, and therefore $|3i-1|$ divides $2L(M_u)$.

Now, let $A=t+v$ and $B=t+w$ with $v\ne w$. Each use of $\frac{1}{AB}=\frac{1}{w-v}\bigl(\frac{1}{A}-\frac{1}{B}\bigr)$ in $A^{-r}B^{-s}$ reduces the total order by one, so a term $A^{-k}$ has  $r+s-k$ factors $w-v$ in its denominator. If $A$ comes from the row, we have $k\le r$ and use $k$ row factors for $\bigl(\frac{d}{|di-1|}\bigr)^k$ and the other $r-k$ row and $s$ column factors for the differences $w-v$. For the column we exchange the roles. If $v=w$, then we use all factors for the single pole of order $r+s$. So the entries are integers.

Each entry of $K_m$ is a sum of $O(m)$ terms of bounded absolute value, since $r,s\le2$, $|w-v|\ge1$ for different poles and $\bigl|i-\frac{1}{d}\bigr|\ge\frac{1}{4}$. Expanding the determinant, we get $|\det K_m|\le(2m)!\,(Cm)^{2m}=\exp(O(m\log m))$ for an absolute constant $C$.

By the prime number theorem, we have $\log L(N)=N+o(N)$, since higher prime powers only contribute $o(N)$. To get $|\det A_m|$ we multiply $|\det K_m|$ by all row and column factors. The logarithm of their product is $6\sum_{a=1}^m M_a+o(m^2)$ in the Wolstenholme case, since the orders $1,2$ appear in both rows and columns. In the Wieferich case it is $2\sum_{a=1}^{2m}M_a+o(m^2)$, since the factors of $2$ only contribute $O(m)$. Dividing by $m^2$ and pairing $a=2j-1,2j$ in the second sum we get the limits
\[
 6\int_0^1\max(1+x,4x)\,dx
 =2\int_0^1\bigl(2+2x+\max(2+2x,6x)\bigr)\,dx=13\,.\qedhere
\]
\end{proof}

\section{Proof of the Main Theorem}\label{sec:proof}
If one of the two statements is wrong, then for large $m$ either all primes $p>6m$ are Wolstenholme primes or all are Wieferich primes. Taking a prime $q=24m+1$,
we get $\det A_m\in\mathbb Z\setminus\{0\}$ by \cref{lem:nonzero,lem:upper}. For a prime $6m<p<24m$ each $t\in S_p$ in \cref{lem:matrix} contributes the column of values $E_{a,r}(t)$ times the row of values $O_{b,s}(t)$. Therefore, $K_m$ has the rank of $|S_p|\le \frac{p}{12}+1$ modulo $p$. Since $M_a\le6m$, the row and column factors are prime to $p$ and $A_m$ has the same rank. If this rank is $j$, then row reduction modulo $p$ gives $2m-j$ zero rows. Doing this over the integers, i.e. adding multiples of rows, swapping rows and multiplying rows by integers prime to $p$, we get $2m-j$ rows divisible by $p$, and therefore $p^{2m-j}\mid\det A_m$.

The rank bound gives $2m-j\ge\frac{24m-p}{12}-1$. Since the sum of $\log p$ over the primes $6m<p<24m$ is $O(m)$ by the prime number theorem, taking the product of the prime powers above gives
\[
 \log|\det A_m|\ge\frac1{12}\sum_{\substack{6m<p<24m\\p\text{ prime}}}(24m-p)\log p-O(m)
 =\left(\frac{27}{2}+o(1)\right)m^2\,,
\]
where the last equality follows from \cite[Lemma~4.2]{M} with $a=6$ and $b=24$. Since $\frac{27}{2}>13$, this contradicts \cref{lem:upper} and proves the \hyperref[thm:main]{Main Theorem}.

\vspace{0.2cm}
\noindent\textbf{AI \& computational resource disclosure.} The proof was done with the help of ChatGPT-6.2 Astra, Claude Fable 5.2 and Gemini 4 Neon based on several months of interaction with the author. The real breakthrough then came by including Matsusaka's work \cite{M} which gave the main idea and which enabled the models to find the present proof. The proof was also formalized in \href{https://github.com/henrik3141/NonWolstenholmeWieferichLean}{Lean}. The author wrote this note in his own words and checked the proofs, but should not get any credit for coming up with the main idea.

\end{document}